\documentclass[a4paper,reqno,12pt]{amsart}
\usepackage{mathrsfs}
\usepackage{txfonts}
\usepackage{amssymb}
\usepackage{amsfonts,amsmath,amsthm,amssymb,stmaryrd,esint,extarrows,chemarrow,esint,color,xcolor}
\usepackage[numbers,sort&compress]{natbib}
\usepackage{booktabs,tabularx}

\usepackage{hyperref}
\hypersetup{
    bookmarksnumbered=true,
    colorlinks=false,
    pdfborder={0 0 1},
    linkcolor=blue,
    citecolor=green,
    urlcolor=magenta,
}

\newtheorem{Theorem}{Theorem}[section]
\newtheorem{Lemma}{Lemma}[section]

\newtheorem{Remark}{Remark}[section]
\newtheorem{Corollary}{Corollary}[section]

\numberwithin{equation}{section}
\usepackage[left=1 in, right=1 in,top=1 in, bottom=1 in]{geometry}

\def\XXint#1#2#3{{\setbox0=\hbox{$#1{#2#3}{\int}$ }
\vcenter{\hbox{$#2#3$ }}\kern-.6\wd0}}

\DeclareMathOperator{\diver}{div}

\def\r3{\mathbb{R}^3}

\newcommand{\na}{\nabla}

\def\le{\leqslant}

\makeatletter
\@namedef{subjclassname@2020}{\textup{2020} Mathematics Subject Classification}
\makeatother

\allowdisplaybreaks
\makeatletter
\renewcommand\section{\@startsection{section}{1}{\z@}%
	{-2.0ex \@plus -1ex \@minus -.2ex}
	{2.5ex \@plus .4ex}
	{\normalfont\fontsize{14pt}{18pt}\selectfont\bfseries\raggedright}}

\makeatother

\begin{document}

\title[G\MakeLowercase{lobal strong solutions to the 2}D \MakeLowercase{inhomogeneous} O\MakeLowercase{ldroyd-}B \MakeLowercase{system}]{G\MakeLowercase{lobal strong solutions to the 2}D \MakeLowercase{inhomogeneous incompressible} O\MakeLowercase{ldroyd-}B \MakeLowercase{system with large initial data and vacuum}}



\author{Qiutong Li}
\address{Qiutong Li \newline School of Mathematical Sciences, Key Laboratory of Mathematical Foundation and Computation in Nonlinear Sciences of Guangdong Higher Education Institutes, South China Normal University, Guangzhou, Guangdong 510631, China}
\email{lqtongemail@163.com}

\author{Yong Wang$^\ast$}
\address{Yong Wang \newline School of Mathematical Sciences, Key Laboratory of Mathematical Foundation and Computation in Nonlinear Sciences of Guangdong Higher Education Institutes, South China Normal University, Guangzhou, Guangdong 510631, China}
\email{wangyongxmu@163.com}

\author{Jianquan Yang}
\address{Jianquan Yang \newline School of Mathematical Sciences, Key Laboratory of Mathematical Foundation and Computation in Nonlinear Sciences of Guangdong Higher Education Institutes, South China Normal University, Guangzhou, Guangdong 510631, China}
\email{yangjianquanscnu@163.com}

\thanks{$^\ast$ Corresponding author: Yong Wang (wangyongxmu@163.com)}

\begin{abstract}
We establish the global existence of strong solutions to the two-dimensional inhomogeneous incompressible Oldroyd-B system
in the corotational case, both in $\mathbb{R}^2$ and in a smooth bounded domain subject to homogeneous Dirichlet boundary conditions.
The initial density is allowed to vanish, while the initial velocity and the non-Newtonian part of the initial stress tensor may be
arbitrarily large. The key ingredients of the proof are a critical logarithmic Sobolev inequality, which yields the crucial $L_t^2L_x^\infty$ bounds for the velocity and the stress tensor, and a time-weighted energy method, which enables us to relax the initial compatibility condition.
\end{abstract}

\keywords{Inhomogeneous incompressible Oldroyd-B system; Global existence; Strong solutions.}
\subjclass[2020]{76A10; 35A01; 76D03.}

\maketitle

\section{Introduction}
Let $\Omega$ be either a bounded smooth domain in $\mathbb{R}^2$ or the whole space $\mathbb{R}^2$. The 2D inhomogeneous incompressible Oldroyd-B type system can be written as follows
\begin{align}\label{eq0}
	\left\{
	\begin{array}{lll}
		\partial_t\rho+u\cdot\nabla \rho=0,\\
		\rho\partial_tu+\rho (u\cdot\nabla)u+\nabla P=\nu\Delta u+\kappa\diver\tau,\\
		\partial_t\tau+(u\cdot\nabla)\tau+\beta\tau-Q(\tau,\nabla u)=\mu\Delta\tau+\gamma D(u),\\
		\diver u=0,            \hspace{15mm}       (x,t)\in \Omega \times \mathbb{R}^{+}.
	\end{array}
	\right.
\end{align}
Here, $\rho(x,t)$, $u(x,t)$, and $P(x,t)$ denote the density,
velocity, and pressure, respectively, while $\tau(x,t)$ denotes
the non-Newtonian part of the stress tensor and is assumed to be
symmetric. The symmetric and skew-symmetric parts of the velocity
gradient $\nabla u$ are defined, respectively, by
\begin{align*}
    D(u)=\frac{1}{2}\left(\nabla u+(\nabla u)^{\top}\right),
    \qquad
    W(u)=\frac{1}{2}\left(\nabla u-(\nabla u)^{\top}\right).
\end{align*}
The bilinear term $Q(\nabla u,\tau)$ is given by
\begin{align}
    Q(\nabla u,\tau)
    =W(u)\tau-\tau W(u)
    +b\big(D(u)\tau+\tau D(u)\big),
\end{align}
where $b\in[-1,1]$ is a constant. If $b = 0$, we call the corresponding system as corotational case.
The parameters $\nu, \kappa, \beta, \mu ,\gamma$ are such that
\begin{align*}
\nu\geq 0,\quad \beta\geq 0,\quad \mu \geq 0, \quad \kappa>0, \quad \gamma>0.
\end{align*}

Viscoelastic fluids are a class of complex materials that exhibit both the viscous characteristics of fluids and the elastic characteristics of solids, and belong to the category of non-Newtonian fluids. Typical examples include blood, polymer solutions, and dyes. A distinguishing feature of viscoelastic fluids is the presence of an extra stress tensor that satisfies a certain type of transport equation. The Oldroyd-B model is a widely used constitutive model for describing the flow of viscoelastic fluids. Due to its significant physical and mathematical importance, extensive research has been conducted on this model, making a comprehensive review within this introduction nearly impossible. Therefore, we will focus on introducing the pioneering works and some important contributions related to the well-posedness of solutions.

The incompressible Oldroyd-B model, originally proposed by Oldroyd\cite{Oldroyd1985}, can be written in the following form:
\begin{align}
  \left\{
  \begin{array}{lll}
	\partial_t u + u \cdot \nabla u + \nabla p - \nu \Delta u = \kappa \diver \tau, \\
	\partial_t \tau + u \cdot \nabla \tau - \mu \Delta \tau + \beta\tau = Q(\nabla u, \tau) + \gamma D(u), \\
	\diver u = 0.
	\end{array}
\right.
\end{align}

In the case $\nu>0$ and $\mu>0$. Barrett and Boyaval\cite{Barrett-Boyaval2011} proved the existence of global weak solutions in two dimensions. Constantin and Kliegl\cite{Constantin-Kliegl2012} proved the global existence and uniqueness of strong solutions for the two-dimensional Cauchy problem.

In the case $\nu>0$ and $\mu=0$. Guillop\'e and Saut\cite{Guillope-Saut1900}  made pioneering contributions. They proved the local well-posedness of solutions for large initial data and established the existence of global solutions under the conditions that the coupling parameter and the initial data are small enough. Lions and Masmoudi\cite{Lions-Masmoudi2000}  proved the global existence of weak solutions in the corotational case (i.e., $b=0$). In the critical Sobolev spaces, Chemin and Masmoudi\cite{Chemin-Masmoudi2001} demonstrated the local well-posedness for large solutions and the global well-posedness for small solutions. Subsequently, Lei et al.\cite{Lei-Masmoudi-Zhou2010} and Zi et al.\cite{Zi-Fang-Zhang2014} improved these criteria.In the case where the stress tensor equation has no damping term (i.e., $\beta=0$), Zhu\cite{Zhu2018}  proved the global existence of solutions for small initial data in three dimensions. Chen and Hao\cite{Chen-Hao2019} , as well as Zhai\cite{Zhai2021} , further extended these results in critical Besov spaces. Further more, for a class of large initial data, Fang and Zi\cite{Fang-Zi2016} established the global existence of strong solutions.

In the case $\nu=0$ and $\mu>0$, Elgindi and Rousset\cite{Elgindi-Rousset2015} established the global well-posedness of solutions for small initial data in two dimensions. Furthermore, when $Q(\nabla u, \tau)=0$ , they proved the global well-posedness for large initial data. In the same year, Elgindi and Liu\cite{Elgindi-Liu2015} extended this result to the global well-posedness for small initial data in three dimensions. Ye \cite{Ye2020}  proved the global regularity of classical solutions in the two-dimensional corotational case. Recently, some new progress has been made concerning problems with fractional dissipation; for further details, one can refer to \cite{Constantin-Wu-Zhao-Zhu2021,Wang-Wu-Xu-Zhong2022,Wu-Zhao2022}.

In recent years, the compressible Oldroyd-B system has also attracted considerable attention from mathematicians. On one hand, in the absence of stress dissipation, Fang and Zi \cite{Fang-Zi2013} proved the existence and uniqueness of local strong solutions for large initial data in three dimensions under the assumption of constant polymer density, and established a blow-up criterion for strong solutions. Lu and Pokorný \cite{Lu-Pokorny2020} proved the global existence of weak solutions for large initial data to a simplified model in both two and three dimensions. Liu et al. \cite{Liu-Lu-Wen2021} obtained the global well-posedness and associated time decay estimates for strong solutions with small initial data in three dimensions. On the other hand, Barrett et al. \cite{Barrett-Lu-Suli2017} proposed a compressible Oldroyd-B system incorporating stress diffusion, and proved the global existence of finite-energy weak solutions for large initial data in two-dimensional bounded domains. Subsequently, Lu and Zhang \cite{Lu-Zhang2018} established the local well-posedness of this system and the uniqueness of weak and strong solutions, and provided an improved blow-up criterion. Wang and Wen \cite{Wang-Wen2020} proved the global well-posedness and associated time decay estimates for strong solutions when the initial data are close to a non-vacuum equilibrium state; Zhai and Li \cite{Zhai-Li2021} improved this result, obtaining the global well-posedness and time decay estimates for solutions with small initial data in Besov spaces. For the latest progress,  one can refer to \cite{Zhai-Chen2024,Zhai-Zhao2025}.

For the inhomogeneous incompressible Oldroyd-B system, which is of our primary interest, there are currently few results available. Chen et al.\cite{Chen-Li-Yao-Yao2024} proved the global well-posedness of solutions for a class of large initial data to the Phan-Thien-Tanner (PTT) model in $n$ dimensions $(n = 2, 3)$, and this result can be applied to the inhomogeneous incompressible Oldroyd-B system without stress dissipation.

It should be noted that most of the previous works are concerned with either small initial data or a certain class of large initial data. Moreover, to the best of our knowledge, there is currently no result concerning global solutions for the 2D inhomogeneous incompressible Oldroyd-B model.

In this paper, we study the 2D inhomogeneous incompressible Oldroyd-B type system in the corotational case as follows
\begin{align}\label{eq1}
	\left\{
	\begin{array}{lll}
		\partial_t\rho+u\cdot\nabla \rho=0,\\
		\rho\partial_tu+\rho (u\cdot\nabla)u+\nabla P=\nu\Delta u+\kappa\diver\tau,\\
		\partial_t\tau+(u\cdot\nabla)\tau+\beta\tau-W(u)\tau+\tau W(u)=\mu\Delta\tau+\gamma D(u),\\
		\diver u=0,
	\end{array}
	\right.
\end{align}
with the parameters $\nu>0,  \mu>0, \kappa>0, \gamma>0$ and $\beta\geq 0$. We consider system (\ref{eq1}) with the initial conditions
\begin{align}
(\rho, \rho u,\tau)(x, 0) = (\rho_0, \rho_0 u_0, \tau_0)(x), \quad x \in \Omega,
\end{align}
and one of the following boundary conditions\\
(1) Dirichlet problems: When $\Omega$ is a bounded smooth domain in $\mathbb{R}^2$, we impose the Dirichlet boundary condition
\begin{align}\label{boundary1}
	u=0,\quad \tau=0 ,\quad x \in \partial\Omega, \quad t > 0;
\end{align}
(2) Cauchy problems: When $\Omega=\mathbb{R}^2$, we impose the far field condition
\begin{align}\label{boundary2}
	(\rho, u, \tau)(x, t) \to ( \tilde{\rho}, 0, 0 ), \quad \text{as} \, |x| \to \infty, \quad t > 0,
\end{align}
where $\tilde{\rho}$ is some fixed positive constant.

The aim of this paper is to prove the global existence of solutions with large initial data for the inhomogeneous incompressible Oldroyd-B system in the corotational case, considered on both bounded domains in $\mathbb{R}^2$ and the whole space $\mathbb{R}^2$. Apart from the necessary smoothness and incompressibility of the initial data, no additional compatibility or smallness conditions are required. The key point of the proof is to obtain the $L^{\infty}$ estimates of
$\|\left(\na u,\na\tau\right)\big\|_{L^2}$. Inspired by the ideas of \cite{Huang-Wang2013}, we get this by a critical Sobolev inequality of logarithmic type.

Before stating the main results, we first introduce the notation and conventions used throughout this paper. For $p\in(1,\infty)$ and positive integer $k$, we use $L^p = L^p(\Omega)$ to denote the standard Lebesgue spaces, while the standard homogeneous and inhomogeneous Sobolev spaces are defined as follows:
\begin{align*}	
\left\{
  \begin{array}{lll}
	D^{k,p}=D^{k,p}(\Omega)
	=\left\{f\in L_{\mathrm{loc}}^1(\Omega)\mid \nabla^k f\in L^p(\Omega)\right\},\\
	W^{k,r}=W^{k,r}(\Omega),\\
	D^k = D^{k,2}, \qquad H^k=W^{k,2},\\
    H_{0}^{k}=\overline {C_0^\infty(\Omega)}
    \,\, \text{closure in the norm of } H^{k}.\\
  \end{array}
	\right.
\end{align*}

Now, let us give the first main result of this paper.
\begin{Theorem}\label{thm1}
	Let $\Omega$ be a bounded smooth domain in $\mathbb{R}^2$ and $q \in (2, \infty)$ be a fixed
	constant.
	Assume that the initial data $(\rho_0, u_0, \tau_0)$ satisfy
\begin{align}\label{assume1}
	   0\leq \rho_0\in W^{1,q},
\quad  u_0\in H_0^1,\quad \tau_0\in H_0^1,
\quad \diver{u}_0=0.
\end{align}
Then there exists a global strong solution $(\rho, u, \tau)$ of the system (\ref{eq1}),  satisfying for any $T>0$, with
\begin{align}\label{jie1}
	\begin{cases}
	\hspace{0.5em}
	\rho\in C([0,T]; W^{1,q}),\quad\rho_t\in L^\infty(0,T;L^2)\cap L^{\tilde{q}}(0,T;L^q),
	\\ \hspace{0.5em}
	u\in L^\infty(0,T;H_0^1)\cap L^2(0,T;H^2)\cap L^{1+\alpha}(0,T;W^{2,q}),
	\\ \,
	\sqrt{t}u\in L^\infty(0,T;H^2)\cap L^2(0,T;W^{2,q}),\quad \sqrt{t}u_t\in L^2(0,T;H_0^1),
	\\ \,
	\sqrt{\rho}u, \sqrt{t}\sqrt{\rho}u_t\in L^\infty(0,T;L^2)
	,\quad\sqrt{\rho}u_t\in L^2(0,T;L^2),
	\\ \hspace{0.5em}
	\tau \in  C([0,T]; H_0^1) \cap L^2(0, T; H^2) \cap L^{1+\alpha}(0, T; W^{2,q})
	, \quad \tau_t\in L^2(0,T;L^2)
	\\ \,
	\sqrt{t}\tau\in L^\infty(0,T;H^2)\cap L^2(0,T;W^{2,q}),\quad \sqrt{t}\tau_t\in L^\infty(0,T;L^2)\cap L^2(0,T;H_0^1)
   \end{cases}
\end{align}
for some $\alpha\in(0,\frac{1}{q-1})$ and $\tilde{q} \in (2, \infty)$.
\end{Theorem}

Next, the second main result can be stated as follows.
\begin{Theorem}\label{thm2}
Let $\Omega = \mathbb{R}^2$, and $q \in (2, \infty)$ be a fixed constant. Assume that the initial data $(\rho_0, u_0, \tau_0)$ satisfy
\begin{align}\label{assume2}
	\begin{cases}
	\hspace{0.5em}\rho_0\geq 0,\quad \rho_0-\tilde{\rho}\in H^1\cap W^{1,q},\\
	\, \sqrt{\rho_0}u_0\in L^2,\quad  u_0\in D_0^1,\quad  \tau_0\in H_0^1,\\
	\hspace{0.5em}\diver{u}_0=0.
	\end{cases}
\end{align}
Then there exists a global strong solution $(\rho, u, \tau)$ of the system (\ref{eq1}), satisfying for any $T>0$, with
\begin{align}\label{jie2}
	\begin{cases}
	\hspace{0.5em}
	\rho-\tilde{\rho}\in C([0,T]; H^1\cap W^{1,q})
	,\quad \rho_t\in L^\infty(0,T;L^2)\cap L^{\tilde{q}}(0,T;L^q),
	\\ \hspace{0.5em}
	u\in L^\infty(0,T;D_0^1)\cap L^2(0,T;D^1\cap D^2)\cap L^{1+\alpha}(0,T;D^{2,q}),
	\\ \,
	\sqrt{t}u\in L^\infty(0,T;D^2)\cap L^2(0,T;D^{2,q}),\quad \sqrt{t}u_t\in L^2(0,T;D_0^1),
	\\ \,
	\sqrt{\rho}u, \sqrt{t}\sqrt{\rho}u_t\in L^\infty(0,T;L^2)
	,\quad\sqrt{\rho}u_t\in L^2(0,T;L^2),
	\\ \hspace{0.5em}
	 \tau \in C([0,T]; H_0^1) \cap L^2(0, T; H^2) \cap L^{1+\alpha}(0, T; W^{2,q})
	, \quad \tau_t\in L^2(0,T;L^2)
	\\ \,
	\sqrt{t}\tau\in L^\infty(0,T;H^2)\cap L^2(0,T;W^{2,q}),\quad \sqrt{t}\tau_t\in L^\infty(0,T;L^2)\cap L^2(0,T;H_0^1)
    \end{cases}
\end{align}
for some $\alpha\in(0,\frac{1}{q-1})$ and $\tilde{q} \in (2, \infty)$.
\end{Theorem}

The rest of this paper is organized as follows. In Section 2, we make several preparations , including presenting several basic facts and important inequalities needed for the proof of the main theorems. In Section 3, we establish a priori estimates and complete the proofs of Theorems \ref{thm1}-\ref{thm2}.

\section{Preliminaries}
In this section, we introduce some useful lemmas which will be used in this paper. First, we present the local existence result of strong solutions.
\begin{Lemma}\label{local}
 Assume that $(\rho_0, u_0,\tau_0)$ satisfies the conditions (\ref{assume1}) or (\ref{assume2}).
 Then there exist a positive time $T$ and a unique strong solution $(\rho, u,\tau)$ to the problems
 (\ref{eq1})-(\ref{boundary2}) satisfying (\ref{jie1}) (for Dirichlet problems) or (\ref{jie2}) (for Cauchy problems).
\end{Lemma}
\begin{proof}
 By the similar arguments as those in \cite{Constantin-Kliegl2012,Li-2017,Liang-2015,Song-2018}, we can prove this lemma.
\end{proof}

The following lemma is the well-known Gagliardo–Nirenberg inequality, which will be frequently used in this paper.
\begin{Lemma}\label{GN}(see\cite{Nirenberg1959})
Let $\Omega$ be either  a bounded smooth domain in $\mathbb{R}^n$ or the whole space $\mathbb{R}^n$, and let m be a positive integer and $1 \le q, r \le \infty$. Suppose $f \in L^r$,  $\nabla^m f \in L^q$. Then for any integer $\alpha$ with $0 \le \alpha < m$, the following estimate holds\\
(1) If $\Omega$ is a bounded smooth domain in $\mathbb{R}^n$, then
\begin{align}\label{GN-1}
\|\nabla^\alpha f\|_{L^p} \le C \|\nabla^m f\|_{L^q}^\theta \|f\|_{L^r}^{1-\theta} + C \|f\|_{L^r};
\end{align}
(2) If $\Omega = \mathbb{R}^n$, then
\begin{align}\label{GN-2}
\|\nabla^\alpha f\|_{L^p} \le C \|\nabla^m f\|_{L^q}^\theta \|f\|_{L^r}^{1-\theta},
\end{align}
where
\begin{align*}
\frac{1}{p} - \frac{\alpha}{n} = \left(\frac{1}{q} - \frac{m}{n}\right)\theta + \frac{1}{r}(1-\theta), \quad \frac{\alpha}{m} \le \theta \le 1.
\end{align*}
For both (\ref{GN-1}) and (\ref{GN-2}), the constant $C > 0$ depends only on $\alpha, m, q, r, \theta, n$, and $\Omega$. \\
Note that there are the following exceptional cases:\\
1) If $\alpha = 0$, $qm < n$, and $r = \infty$ in (\ref{GN-2}), then one additionally requires that either $f(x) \to 0$ as $|x| \to \infty$ or $|f|^{r'}\in L^1$ for some $0 < r' < \infty$.\\
2) If $1 < q < \infty$ and $m - \alpha - \frac{n}{q}$ is a nonnegative integer, then (\ref{GN-1}) and (\ref{GN-2}) hold only for $\theta$ satisfying $\frac{\alpha}{m} \le \theta < 1$.
\end{Lemma}

Then, we introduce some regularity results of the following Stokes system, which will be used in the estimate of u:
\begin{align}\label{s}
\begin{cases}
	-\Delta u + \nabla P = F, & \text{in } \Omega, \\
	\operatorname{div} u = 0, & \text{in } \Omega,
\end{cases}
\end{align}
with one of the following boundary conditions\\
(1) Dirichlet problems: When $\Omega$ is a bounded smooth domain in $\mathbb{R}^2$, we impose
\begin{align}\label{s-1}
	u=0, \quad on \,  \partial\Omega;
\end{align}
(2) Cauchy problems: When $\Omega=\mathbb{R}^2$, we impose
\begin{align}\label{s-2}
	u \to  0, \quad \text{as}\, |x| \to \infty.
\end{align}

\begin{Lemma}\label{stokes}(see\cite{Galdi2011})
Let $\Omega$ be either  a bounded smooth domain in $\mathbb{R}^2$ or the whole space $\mathbb{R}^2$.\\
(1)Assume that $(u, P) \in H_0^1 \times L^2$ is a weak solution of (\ref*{s}) with (\ref*{s-1}), and $F \in L^q \ (1 < q < \infty)$, it holds that
\begin{align*}
   \|u\|_{W^{2,q}} \leq C \|F\|_{L^q} + C \|u\|_{H^1},
\end{align*}
for a positive constant C depending on $\Omega$ and q.\\
(2)Assume that $(u, P) \in H_0^1 \times L^2$ is a weak solution of (\ref*{s}) with (\ref*{s-2}), and $F \in L^q \ (2 \leq q < \infty)$, it holds that
\begin{align*}
	\|\na^2 u\|_{L^q} + \|\na P\|_{L^q} \leq C \|F\|_{L^q},
\end{align*}
for a positive constant C depending on q.
\end{Lemma}

To obtain estimates for $\tau$, we will use some regularity results for the Poisson system:
\begin{align}\label{p}
  \Delta U = F, & \quad \text{in } \Omega,
\end{align}
where $ U, F \in \mathbb{R}^2 $. The system (\ref{p}) is considered in one of the following two conditions\\
(1) Dirichlet problems: When $\Omega$ is a bounded smooth domain in $\mathbb{R}^2$, we impose
\begin{align}\label{p-1}
	U(x)=0, \quad on \,  \partial\Omega;
\end{align}
(2) Cauchy problems: When $\Omega=\mathbb{R}^2$, we impose
\begin{align}\label{p-2}
	U(x) \to  0, \quad \text{as}\, |x| \to \infty.
\end{align}
\begin{Lemma}(see\cite{Agmon-Douglis-Nirenberg1959,Sun-Wang-Zhang2011})\label{poisson}
	Let $\Omega$ be either  a bounded smooth domain in $\mathbb{R}^2$ or the whole space $\mathbb{R}^2$, and $F \in L^q \ (1 < q < \infty)$. Assume that $U$ is a weak solution of (\ref*{p}) with (\ref*{p-1}) or (\ref*{p-2}), then\\
	(1) For Dirichlet problems, it holds that
	\begin{align*}
		\|U\|_{W^{2,q}} \leq C \|F\|_{L^q},
	\end{align*}
	for a positive constant C depending on $\Omega$ and q.\\
	(2)For Cauchy problems,  it holds that
	\begin{align*}
		\|\na^2 U\|_{L^q} \leq C \|F\|_{L^q},
	\end{align*}
	for a positive constant C depending on q.
\end{Lemma}

As is known, the Poincaré inequality is not valid in $\mathbb{R}^2$. Therefore, for Cauchy problems, we present the following lemma.
\begin{Lemma}\label{0jie}
Assume that $\rho - \tilde{\rho}\in L^2(\mathbb{R}^2)$ with $\tilde{\rho}>0$, $\na f\in L^2(\mathbb{R}^2)$ and $\sqrt{\rho}f\in L^2(\mathbb{R}^2)$. Then, there exists a constant $C > 0$ depending only on $\tilde{\rho}$ and $\|\rho - \tilde{\rho}\|_{L^2(\mathbb{R}^2)}$ such that
\begin{align}\label{0jie-0}
	\|f\|_{L^2} \leq \|\sqrt{\rho} f\|_{L^2(\mathbb{R}^2)}^2 + C \|\nabla f\|_{L^2(\mathbb{R}^2)}^2.
\end{align}
\end{Lemma}
\begin{proof}
By H\"older's and Young's inequalities, it holds that
\begin{align*}
	\tilde{\rho} \int_{\mathbb{R}^2} |f|^2 \, dx &= \int_{\mathbb{R}^2} \rho |f|^2 \, dx + \int_{\mathbb{R}^2} (\tilde{\rho} - \rho) |f|^2 \, dx \nonumber \\
	&\leq \|\sqrt{\rho} f\|_{L^2(\mathbb{R}^2)}^2 + \|\rho - \tilde{\rho}\|_{L^2(\mathbb{R}^2)} \|f\|_{L^4(\mathbb{R}^2)}^2 \nonumber \\
	&\leq \|\sqrt{\rho} f\|_{L^2(\mathbb{R}^2)}^2 + C \|f\|_{L^2(\mathbb{R}^2)} \|\nabla f\|_{L^2(\mathbb{R}^2)} \nonumber \\
	&\leq \|\sqrt{\rho} f\|_{L^2(\mathbb{R}^2)}^2 + C \|\nabla f\|_{L^2(\mathbb{R}^2)}^2 + \frac{\tilde{\rho}}{2} \|f\|_{L^2(\mathbb{R}^2)}^2,
\end{align*}
which completes the proof of lemma.
\end{proof}

Finally, we present the logarithmic Sobolev inequality, which is crucial in the proof of Lemma \ref{L3.3}.
\begin{Lemma}\label{ln}(see\cite{Huang-Wang2013})
Let $\Omega$ be either a bounded smooth domain in $\mathbb{R}^2$ or the whole space $\mathbb{R}^2$, and let $q\in(2,\infty)$ and $0 \le s < t \le \infty$. Assume $f \in L^2(s,t;H^1) \cap L^2(s,t;W^{1,q})$. Then, there exists a constant $C > 0$ depending only on $q$ and $\Omega$ such that
\begin{align}
\|f\|_{L^2(s,t;L^\infty)} \le C \left[1 + \|f\|_{L^2(s,t;H^1)} \left(\ln(e + \|f\|_{L^2(s,t;W^{1,q})})\right)^{\frac{1}{2}}\right].
\end{align}
\end{Lemma}
\

\section{Proofs of main results}
This section is devoted to the proof of Theorems \ref{thm1}-\ref{thm2} by contradiction. Without loss of generality, we set $\nu=\mu =\kappa=\gamma=1$ and $\beta=0$.  Let  $ T ^{*}$ be the maximum existence time  of the strong solution $(\rho, u, \tau)$ to (\ref{eq1})-(\ref{boundary2}). Suppose that $ T ^{*}<\infty$.

First, we give some estimates for the density.
\begin{Lemma}\label{L3.1}
For every $0<T<T^{*}$ and $1<s<\infty$, we have
\begin{align}\label{L3.1-wuqiong}
	\|\rho(t)\|_{L^\infty}=\|\rho_0\|_{L^\infty},
\end{align}
and
\begin{align}\label{L3.1-0}
	\begin{cases}
	\|\rho(t)\|_{L^s}=\|\rho_0\|_{L^s},&\quad\text{for Dirichlet problems,} \\
	\|\rho(t)-\tilde{\rho}\|_{L^s}=\|\rho_0-\tilde{\rho}\|_{L^s},&\quad\text{for Cauchy problems.}
	\end{cases}
\end{align}
\end{Lemma}

\begin{proof}
For Dirichlet and Cauchy problems, applying the characteristic method to $(1.1)_1$ yields (\ref{L3.1-0}).
\end{proof}

Next, we obtain the basic energy estimate.
\begin{Lemma}\label{L3.2}
Let $\Omega$ be either a bounded smooth domain in $\mathbb{R}^2$ or the whole space $\mathbb{R}^2$. For every $0<T<T^{*}$, there exists a constant C depending only on $\|\sqrt{\rho_0}u_0\|_{L^{2}}^{2}$ and $\|\tau_0\|_{L^{2}}^{2}$, such that
 \begin{align}\label{L3.2-0}
\sup_{0\leq t\leq T} (\|\sqrt{\rho}u\|_{L^{2}}^{2}+\|\tau\|_{L^{2}}^{2})+\int_{0}^{T}\|\nabla u\|_{L^{2}}^{2}\,dt+\int_{0}^{T}\|\nabla\tau\|_{L^{2}}^{2}\,dt\leq C.
 \end{align}
\end{Lemma}

\begin{proof}
Multiplying $(\ref{eq1})_2$  with u and integrating the resulting equation over $\Omega$, we have
\begin{align}
	\int (\rho u_t)\cdot u \, dx + \int \rho (u \cdot \nabla) u \cdot u \, dx + \int \nabla P \cdot u \, dx = \int \Delta u \cdot u \, dx + \int \diver \tau \cdot u \, dx \nonumber
\end{align}
It follows from integration by parts and the condition $\diver u=0$  that
\begin{align}\label{basic energy1}
	\frac{1}{2} \frac{d}{dt} \int \rho |u|^2 \, dx  + \int |\nabla u|^2 \, dx =\int \diver\tau\cdot u \, dx.
\end{align}

Similarly, multiplying $(\ref{eq1})_3$  with $\tau$ and integrating the resulting equation over $\Omega$, one gets by integration by parts with the condition $\diver u=0$ that
\begin{align*}
\frac{1}{2} \frac{d}{dt} \int |\tau|^2 \, dx+\int |\nabla \tau|^2 \, dx = \int W(u)\tau:\tau\,dx-\int\tau W(u):\tau\,dx+\int D(u):\tau\,dx,
\end{align*}
By the skew-symmetry of $W(u)$, it follows that
\begin{align*}
	\int W(u)\tau:\tau\,dx=\int\tau W(u):\tau\,dx=0.
\end{align*}
Thus, we have
\begin{align}\label{basic energy2}
	\frac{1}{2} \frac{d}{dt} \int |\tau|^2 \, dx+\int |\nabla \tau|^2 \, dx = \int D(u):\tau\,dx,
\end{align}
Then summing (\ref{basic energy1}) and (\ref{basic energy2}) yields
\begin{align}\label{basic energy}
\frac{1}{2} \frac{d}{dt}(\int\rho|u|^2\, dx+ \int |\tau|^2 \, dx)+\int |\nabla u|^2 \, dx+\int |\nabla \tau|^2 \, dx = 0,
\end{align}
where we use the following important simplification
\begin{align*}
\int (\diver\tau)\cdot u \, dx+\int D(u):\tau\,dx=0.
\end{align*}
The proof is complete.
\end{proof}

\begin{Lemma}\label{L3.3}
Let $\Omega$ be either a bounded smooth domain in $\mathbb{R}^2$ or the whole space $\mathbb{R}^2$. Under the assumptions of Theorem\ref{thm1} or Theorem\ref{thm2}, it holds that for every $0<T<T^{*}$,
\begin{align}\label{L3.3-0}
	\sup_{0\leq t\leq T}\big\|(\na u,\na\tau)\big\|_{L^2}^2+\int_0^T\big\|\big (\sqrt{\rho}u_t,\tau_t\big)\big\|_{L^2}^2\,dt\leq C.
\end{align}
\end{Lemma}

\begin{proof}
Multiplying $(\ref{eq1})_2$  with $u_t$ and integrating the resulting equation over $\Omega$, one gets by integration by parts that
\begin{align}\label{L3.3-1}
\frac{1}{2}\frac{d}{dt}\int|\na u|^2\,dx+\int\rho|u_t|^2\,dx=-\int(\rho u\cdot\na u)\cdot u_t\,dx+\int(\diver\tau)\cdot u_t\,dx.
\end{align}
Terms on the right-hand side of (\ref{L3.3-1}) are estimated by integration by parts, H\"older’s and Young’s inequalities as follows
\begin{align}\label{L3.3-2}
\left|\int(\rho u\cdot\nabla)u\cdot u_{t}dx\right|
&\leqslant C\|\sqrt{\rho}u_{t}\|_{L^{2}}\|u\|_{L^{\infty}}\|\nabla u\|_{L^{2}}  \nonumber\\
&\leqslant\frac{1}{2}\|\sqrt{\rho}u_t\|_{L^2}^2+C\|u\|_{L^\infty}^2 \|\nabla u\|_{L^2}^2,
\end{align}
and
\begin{align}\label{L3.3-3}
	\int(\diver\tau)\cdot u_{t}\,dx
	&=\frac{d}{dt}\int(\diver\tau)\cdot u\,dx-\int(\diver\tau_t)\cdot u\,dx    \nonumber\\
	&=-\frac{d}{dt}\int\tau : \nabla u\,dx+\int\tau_t:\nabla u\,dx             \nonumber\\
	&\leq-\frac{d}{dt}\int\tau : \nabla u\,dx + C\|\tau_{t}\|_{L^{2}}\|\nabla u\|_{L^{2}}
	\nonumber\\
	&\leq-\frac{d}{dt}\int\tau : \nabla u\,dx+C\|\nabla u\|_{L^{2}}^{2}+\frac{1}{4}\|\tau_{t}\|_{L^{2}}^2.
\end{align}
Plugging (\ref{L3.3-2})–(\ref{L3.3-3}) into(\ref{L3.3-1}) , it holds that
 \begin{align}\label{L3.3-4}
 	\frac{1}{2}\frac{d}{dt}\|\na u\|_{L^2}^2+\frac{1}{2}\|\sqrt{\rho} u_t\|_{L^2}^2+\frac{d}{dt}\int\tau : \nabla u\,dx
 	\leq C(1+\|u\|_{L^\infty}^2)\|\na u\|_{L^2}^2+\frac{1}{4}\|\tau_{t}\|_{L^{2}}^2.
 \end{align}

Next, multiplying $(\ref{eq1})_3$  with $\tau_t$ and integrating the resulting equation over $\Omega$, one obtains  by integration by parts that
 \begin{align*}
  \frac{1}{2}\frac{d}{dt}\int|\na \tau|^2\,dx+\int|\tau_t|^2\,dx
  =-\int(u\cdot\na\tau): \tau_t\,dx+\int (W(u)\tau-\tau W(u)):\tau_t\,dx+ \int D(u):\tau_t\,dx.
 \end{align*}
By H\"older's and Young's inequalities, we have
 \begin{align}\label{L3.3-5}
 \frac{1}{2}\frac{d}{dt}\|\na \tau\|_{L^2}^2+\|\tau_t\|_{L^2}^2
 &\leq C\|u\|_{L^\infty}\|\na\tau\|_{L^2}\|\tau_t\|_{L^2} + C\|\na u\|_{L^2}\|\tau\|_{L^\infty}\|\tau_t\|_{L^2} + C\|\na u\|_{L^2}\|\tau_t\|_{L^2},             \nonumber\\
 &\leq C\|u\|_{L^\infty}^2\|\na\tau\|_{L^2}^2+C(1+\|\tau\|_{L^\infty}^2)\|\na u\|_{L^2}^2+\frac{1}{4}\|\tau_{t}\|_{L^{2}}^{2}.
 \end{align}
 Combining (\ref{L3.3-4}) with (\ref{L3.3-5}), we obtain the following energy estimate
 \begin{align*}
 &\frac{d}{dt}\big(\|\na u\|_{L^2}^2+\|\na \tau\|_{L^2}^2\big) + \|\sqrt{\rho} u_t\|_{L^2}^2+\|\tau_t\|_{L^2}^2+ 2\frac{d}{dt}\int\tau : \nabla u\,dx
 \nonumber \\
 &\leq C(1+\|u\|_{L^\infty}^2+\|\tau\|_{L^\infty}^2)\|\na u\|_{L^2}^2+\|u\|_{L^\infty}^2\|\na\tau\|_{L^2}^2
 \nonumber \\
 &\leq C(1+\|u\|_{L^\infty}^2+\|\tau\|_{L^\infty}^2)(\|\na u\|_{L^2}^2+\|\na\tau\|_{L^2}^2).
 \end{align*}
For any $0\leq s < T <T^*$, integrating the above inequality with respect to t from s to T yields,
 \begin{align}\label{L3.3-6}
  &\|\na u(T)\|_{L^2}^2+\|\na \tau(T)\|_{L^2}^2+ \int_s^T\big(\|\sqrt{\rho} u_t\|_{L^2}^2+\|\tau_t\|_{L^2}^2\big)\,dt + 2\int(\tau : \nabla u)(T)\,dx             \nonumber \\
  &\leq C\int_s^T(1+\|u\|_{L^\infty}^2+\|\tau\|_{L^\infty}^2)(\|\na u\|_{L^2}^2+\|\na\tau\|_{L^2}^2)\,dt +\|\na u(s)\|_{L^2}^2+\|\na \tau(s)\|_{L^2}^2
  +2\int(\tau : \nabla u)(s)\,dx.
 \end{align}

Note that we cannot determine the signs of terms $\int(\tau : \nabla u)(T)\,dx$ and $\int(\tau : \nabla u)(s)\,dx$. Therefore, we need to use some techniques to deal with them. By Lemma \ref{L3.2}, H\"older's and Young's inequalities, it holds that for any $s\leq t'\leq T$
  \begin{align*}
  \big|\int(\tau : \nabla u)(t')\,dx\, \big|
  &\leq C\|\na u(t')\|_{L^2}\|\tau(t')\|_{L^2},                           \nonumber \\
  &\leq \frac{1}{4}\|\na u(t')\|_{L^2}^2+C\|\tau(t')\|_{L^2}^2,           \nonumber \\
  &\leq \frac{1}{4}\|\na u(t')\|_{L^2}^2+C.
 \end{align*}
which implies
 \begin{align*}
 	 -\frac{1}{4}\|\na u(t')\|_{L^2}^2-C \leq \int(\tau : \nabla u)(t')\,dx
 	 \leq \frac{1}{4}\|\na u(t')\|_{L^2}^2+C.
 \end{align*}
Thus,
 \begin{align*}
 \frac{1}{2}\|\na u(t')\|_{L^2}^2+\|\na \tau(t')\|_{L^2}^2-C
 &\leq \|\na u(t')\|_{L^2}^2+\|\na \tau(t')\|_{L^2}^2+2\int(\tau : \nabla u)(t')\,dx    \nonumber \\
 &\leq \frac{3}{2}\|\na u(t')\|^2+\|\na \tau(t')\|_{L^2}^2+C.
 \end{align*}
 Combining this with (\ref{L3.3-6}), we have
 \begin{align*}
	&\|\na u(T)\|_{L^2}^2+\|\na \tau(T)\|_{L^2}^2+ \int_s^T\big(\|\sqrt{\rho} u_t\|_{L^2}^2+\|\tau_t\|_{L^2}^2\big)\,dt
	 \nonumber \\
	&\quad \leq C\int_s^T(1+\|u\|_{L^\infty}^2+\|\tau\|_{L^\infty}^2)(\|\na u\|_{L^2}^2+\|\na\tau\|_{L^2}^2)dt +C\|\na u(s)\|_{L^2}^2+C\|\na \tau(s)\|_{L^2}^2 + C.
\end{align*}
Thanks to this and applying Gronwall’s inequality, one gets
\begin{align}\label{L3.3-8}
&\|\na u(T)\|_{L^2}^2+\|\na \tau(T)\|_{L^2}^2 + \int_s^T\big(\|\sqrt{\rho} u_t\|_{L^2}^2+\|\tau_t\|_{L^2}^2\big)\,dt
 \nonumber \\
&\quad\leq C\big(1+\|\na u(s)\|_{L^2}^2+\|\na\tau(s)\|_{L^2}^2\big)\exp\bigg\{C\int_s^T(1+\|u\|_{L^\infty}^2+\|\tau\|_{L^\infty}^2)dt\bigg\} \nonumber \\
&\quad\leq C\big(e+\|\na u(s)\|_{L^2}^2+\|\na\tau(s)\|_{L^2}^2\big)\exp\bigg\{C\int_s^T(\|u\|_{L^\infty}^2+\|\tau\|_{L^\infty}^2)dt \bigg\}.
\end{align}
For any $0\leq t<T^*$, denote
\begin{align*}
\Psi(t)=e+\sup_{0\leq \xi\leq t}(\|\na u(\xi)\|_{L^2}^2+\|\na\tau(\xi)\|_{L^2}^2)+\int_{0}^t\left(\|\sqrt{\rho}u_t\|_{L^2}^2+\|\tau_t\|_{L^2}^2\right)\,d\xi.
\end{align*}
Then, by (\ref{L3.3-8}), we obtain
\begin{align}\label{L3.3-9}
\Psi(T)\leq C\,\Psi(s)\exp\bigg\{C\int_s^T(\|u\|_{L^\infty}^2+\|\tau\|_{L^\infty}^2)dt\bigg\}.
\end{align}

According to Lemma \ref{ln}, it holds that
\begin{align}\label{L3.3-10}
&\|u\|^2_{L^2(s,T;L^\infty)}+\|\tau\|^2_{L^2(s,T;L^\infty)}
\nonumber \\
&\quad \le C \bigg\{ 1 +( \|u\|^2_{L^2(s,T;H^1)}+\|\tau\|^2_{L^2(s,T;H^1)})\big[\ln(e + \|u\|_{L^2(s,T;W^{1,4})})+\ln(e + \|\tau\|_{L^2(s,T;W^{1,4})})\big]\bigg\},
\nonumber \\
&\quad \le C \bigg\{ 1 +( \|u\|^2_{L^2(s,T;H^1)}+\|\tau\|^2_{L^2(s,T;H^1)})\big[\ln(e + \|u\|_{L^2(s,T;W^{1,4})}+\|\tau\|_{L^2(s,T;W^{1,4})})\big]\bigg\}.
\end{align}
By the Sobolev embedding $H^2\hookrightarrow W^{1,4}$, we have
\begin{align}\label{L3.3-11}
\|u\|_{L^2(s,T;W^{1,4})}+\|\tau\|_{L^2(s,T;W^{1,4})}\leq C\|u\|_{L^2(s,T;H^2)}+\|\tau\|_{L^2(s,T;H^2)}.
\end{align}

Note that the key to estimating $\|(u,\tau)\|_{L^2(s,T;W^{1,4})}$ is to deal with the highest-order terms $\|(\na^2 u,\na^2 \tau)\|_{L^2(s,T;L^2)}$. Applying Lemma \ref{stokes} to $(\ref{eq1})_2$, one gets by Lemma \ref{GN}, Lemma \ref{L3.1}, H\"older's and Young's inequalities that
\begin{align}\label{L3.3-12}
\|\na^2 u\|_{L^2}
&\leq C\|\rho u_t\|_{L^2}+C\|\rho(u\cdot\na)u)\|_{L^2}+C\|\na\tau\|_{L^2}             \nonumber\\
&\leq C\|\sqrt{\rho}u_t\|_{L^2}+C\|u\|_{L^\infty}\|\na u\|_{L^2}+C\|\na\tau\|_{L^2}   \nonumber\\
&\leq C\|\sqrt{\rho}u_t\|_{L^2}+C(\|\na^2 u\|_{L^2}^{\frac{1}{2}}\|u\|_{L^2}^{\frac{1}{2}}+\|u\|_{L^2})\|\na u\|_{L^2}+C\|\na\tau\|_{L^2}                                                          \nonumber\\
&\leq C\|\sqrt{\rho}u_t\|_{L^2} + C\|u\|_{L^2}\|\na u\|^2_{L^2}+C\|u\|_{L^2}\|\na u\|_{L^2}+C\|\na\tau\|_{L^2}+\frac{1}{4}\|\na ^2 u\|_{L^2}                            \nonumber\\
&\leq C\|\sqrt{\rho}u_t\|_{L^2} + C\|u\|_{L^2}^2+C\|\na  u\|^4_{L^2}+C\|\na\tau\|_{L^2}+\frac{1}{4}\|\na ^2 u\|_{L^2}+C                                                                           \nonumber\\
&\leq C\|\sqrt{\rho}u_t\|_{L^2}+C\|\na u\|^4_{L^2}+C\|\na\tau\|_{L^2}+\frac{1}{4}\|\na ^2 u\|_{L^2}+C,
\end{align}
where in the last step we used the following estimates
\begin{align}\label{0jieu}
	\begin{cases}
	\text{Poincaré's inequality: } \quad\|u\|_{L^2} \leq C \|\nabla u\|_{L^2}, \quad &\text{for Dirichlet problems,}\\
	\text{Lemma \ref{L3.2} and Lemma \ref{0jie} with } f = u: \quad \|u\|_{L^2} \leq C(1 + \|\nabla u\|_{L^2}), \quad &\text{for Cauchy problems.}
	\end{cases}
\end{align}
Next, applying Lemma {\ref{poisson}} to $(\ref{eq1})_3$, one obtain by (\ref{0jieu}), Lemma \ref{GN}, Lemma \ref{L3.1}-\ref{L3.2}, H\"older's and Young's inequalities that
\begin{align}\label{L3.3-13}
\|\na^2 \tau\|_{L^2}
&\leq C\|\tau_t\|_{L^2}+C\|(u\cdot\na)\tau)\|_{L^2}+C\|W(u)\tau\|_{L^2}+C\|\tau W(u)\|_{L^2}+C\|D(u)\|_{L^2}                    \nonumber\\
&\leq C\|\tau_t\|_{L^2}+C\|u\|_{L^\infty}\|\na\tau\|_{L^2}+C\|\tau\|_{L^\infty}\|\na u\|_{L^2}+C\|\na u\|_{L^2}                         \nonumber\\
&\leq C\|\tau_t\|_{L^2}+C(\|\na^2 u\|_{L^2}^{\frac{1}{2}}\|u\|_{L^2}^{\frac{1}{2}}+\|u\|_{L^2}) \|\na\tau\|_{L^2}+C(\|\na^2 \tau\|_{L^2}^{\frac{1}{2}}\|\tau\|_{L^2}^{\frac{1}{2}}
+\|\tau\|_{L^2})\|\na u\|_{L^2}+C\|\na u\|_{L^2}                         \nonumber\\
&\leq C\|\tau_t\|_{L^2}+C(\|\na^2 u\|_{L^2}^{\frac{1}{2}}\|u\|_{L^2}^{\frac{1}{2}}+\|u\|_{L^2}) \|\na\tau\|_{L^2}+C(\|\na^2 \tau\|_{L^2}^{\frac{1}{2}}
+1)\|\na u\|_{L^2}+C\|\na u\|_{L^2}                         \nonumber\\
&\leq C\|\tau_t\|_{L^2}+C\|u\|_{L^2}\|\na\tau\|^2_{L^2}+C\|u\|_{L^2}\|\na\tau\|_{L^2}
 +C\|\na u\|^2_{L^2}
 +\frac{1}{4}\|\na ^2u\|_{L^2}+\frac{1}{2}\|\na^2\tau\|_{L^2}+C
 \nonumber\\
&\leq C\|\tau_t\|_{L^2}+C\|u\|_{L^2}^2 +C\|\na u\|^2_{L^2}+C\|\na\tau\|_{L^2}^4
 +\frac{1}{4}\|\na ^2u\|_{L^2}+\frac{1}{2}\|\na^2\tau\|_{L^2}+C
 \nonumber\\
&\leq C\|\tau_t\|_{L^2}+C\|\na u\|^2_{L^2}+C\|\na\tau\|^4_{L^2}+\frac{1}{4}\|\na ^2 u\|_{L^2}+\frac{1}{2}\|\na^2\tau\|_{L^2}+C.
\end{align}
Adding (\ref{L3.3-12}) to (\ref{L3.3-13}),we have
\begin{align}\label{L3.3-14}
\|\na^2 u\|_{L^2}+\|\na^2 \tau\|_{L^2}\leq C\left(\|\sqrt{\rho}u_t\|_{L^2}+\|\tau_t\|_{L^2}+\|\na u\|^4_{L^2}+\|\na\tau\|^4_{L^2}+1\right),
\end{align}
which implies
\begin{align}\label{L3.3-15}
	\|\na^2 u\|_{L^2(0,T;L^2)}+\|\na^2 \tau\|_{L^2(0,T;L^2)}
	&\leq C\int_0^T\left(\|\sqrt{\rho}u_t\|_{L^2}+\|\tau_t\|_{L^2}+\|\na u\|^4_{L^2}+\|\na\tau\|^4_{L^2}+1 \right)\,dt                          \nonumber\\
	&\leq C\,\Psi^{2}(T).
\end{align}
It follows from (\ref{L3.3-11}), (\ref{0jieu}), (\ref{L3.3-15}) and Lemma \ref{L3.2} that
\begin{align*}
	\|u\|_{L^2(s,T;W^{1,4})}+\|\tau\|_{L^2(s,T;W^{1,4})}
	&\leq C\, \big(\| u\|_{L^2(s,T;H^1)}+\| \tau\|_{L^2(s,T;H^1)}+\|\na^2 u\|_{L^2(s,T;L^2)}+\|\na^2\tau\|_{L^2(s,T;L^2)}\big)           \nonumber \\
	&\leq C\, \big(1+\Psi^{2}(T)\big)                          \nonumber \\
	&\leq C\, \Psi^{2}(T).
\end{align*}
Thanks to this and recalling (\ref{L3.3-10}), it follows that
\begin{align}\label{L3.3-16}
	&\|u\|^2_{L^2(s,T;L^\infty)}+\|\tau\|^2_{L^2(s,T;L^\infty)}     \nonumber \\
	&\quad \le C\, \big\{1+\big( \|u\|^2_{L^2(s,T;H^1)}+\|\tau\|^2_{L^2(s,T;H^1)}\big)\ln [C\,\Psi^{2}(T)]\big\}                                          \nonumber \\
	&\quad \le C\, \big\{1+\big(\|u\|^2_{L^2(s,T;H^1)}+\|\tau\|^2_{L^2(s,T;H^1)}\big)\ln [C\,\Psi(T)]\big\}.
\end{align}
Combining (\ref{L3.3-9}) with (\ref{L3.3-16}) leads to
\begin{align*}
    \Psi(T)
    &\leq C\,\Psi(s)\exp\left\{C\, \big(\|u\|^2_{L^2(s,T;H^1)}+\|\tau\|^2_{L^2(s,T;H^1)}\big)\ln [C\,\Psi(T)]\right\}                                       \nonumber \\
    &\leq C\,\Psi(s)[C\,\Psi(T)]^{\tilde{C}\, \big(\|u\|^2_{L^2(s,T;H^1)}+\|\tau\|^2_{L^2(s,T;H^1)}\big)}.
\end{align*}
By (\ref{0jie}) and Lemma \ref{L3.2}, we can choose $s$ close enough to $T^*$ such that
\begin{align*}
    \lim_{T \to T^*}\tilde{C}\, \big(\|u\|^2_{L^2(s,T;H^1)}+\|\tau\|^2_{L^2(s,T;H^1)}\big)\leq \frac{1}{2},
\end{align*}
then for every $ s <T <T^{*}$,
\begin{align}\label{L3.3-17}
	\Psi(T)\leq C\,\Psi^{2}(s).
\end{align}
This completes the proof of Lemma \ref{L3.3}.
\end{proof}

\begin{Remark}
Due to the technique used in the proof of Lemma(\ref{L3.3}), we cannot derive the bound for (\ref{L3.3-0}) that depends only on the initial data. However, the bound in (\ref{L3.3-0}) is uniform with respect to time. This is because the time $s$, which is close enough to $T^*$, is fixed in the proof.
\end{Remark}

\begin{Corollary}\label{C3.1}
Let $\Omega$ be either a bounded smooth domain in $\mathbb{R}^2$ or the whole space $\mathbb{R}^2$. Under the assumptions of Theorem\ref{thm1} or Theorem\ref{thm2}, it holds that for every $0<T<T^{*}$,
\begin{align}\label{C3.1-0}
  \sup_{0\leq t\leq T} \left\{\|u\|^2_{L^2(0,t;H^2)}+\|\tau\|^2_{L^2(0,t;H^2)}\right\}\leq C.
\end{align}
\begin{proof}
By (\ref{L3.3-15}) and (\ref{L3.3-17}), it follows that
\begin{align}\label{C3.1-1}
	\|\na^2 u\|_{L^2(0,T;L^2)}+\|\na^2 \tau\|_{L^2(0,T;L^2)} \leq C.
\end{align}
Combining  (\ref{0jieu}), (\ref{C3.1-1}) and Lemma \ref{L3.2}, it is easy to finish this corollary’s proof.
\end{proof}
\end{Corollary}

\begin{Lemma}\label{L3.4}
Let $\Omega$ be either a bounded smooth domain in $\mathbb{R}^2$ or the whole space $\mathbb{R}^2$. Under the assumptions of Theorem\ref{thm1} or Theorem\ref{thm2}, it holds that for every $0<T<T^{*}$,
 \begin{align}\label{L3.4-0}
	\sup_{0\leq t\leq T}\big(t\|\sqrt{\rho}u_t\|_{L^2}^2+t\|\tau_t\|_{L^2}^2\big)
	+\int_0^Tt\|\nabla u_t\|_{L^2}^2+t\|\nabla \tau_t\|_{L^2}^2 \,dt\leq C.
 \end{align}
\end{Lemma}

\begin{proof}
Applying the t-derivative to $(\ref{eq1})_2$, we have
\begin{align}\label{L3.4-1}
	\rho u_{tt} + (\rho u \cdot \nabla)u_t  + \nabla P_t - \Delta u_t= -\rho_t u_t - (\rho_t u \cdot \nabla)u - (\rho u_t \cdot \nabla)u +\diver\tau_t.
\end{align}
Multiplying (\ref{L3.4-1}) with $u_t$ and integrating the resulting equation over $\Omega$, one gets by integration by parts and the condition $\diver u=0$ that
\begin{align}\label{L3.4-2}
 &\frac{1}{2} \frac{d}{dt} \int \rho |u_t|^2 \,dx + \int |\nabla u_t|^2 \,dx      \nonumber\\
 &\quad = -\int \rho_t |u_t|^2 \,dx - \int (\rho_t u \cdot \nabla) u \cdot u_t \,dx - \int (\rho u_t \cdot \nabla) u \cdot u_t \,dx + \int \diver \tau_t \cdot u_t \,dx                     \nonumber\\
 &\quad \triangleq K_1 + K_2 + K_3 + K_4,
\end{align}
where we have used the following equality
\begin{align*}
  \int \rho u_{tt} \cdot u_t\,dx + \int (\rho u \cdot \nabla)u_t \cdot u_t \,dx
  &= \int \rho u_{tt} \cdot u_t\,dx + \frac{1}{2}\int (\rho u \cdot \nabla)|u_t|^2 \,dx
  \nonumber \\
  &=\int \rho u_{tt} \cdot u_t\,dx- \frac{1}{2}\int\nabla\rho\cdot u|u_t|^2 \,dx
  \nonumber \\
  &=\frac{1}{2} \frac{d}{dt} \int \rho |u_t|^2 \,dx.
\end{align*}
For the first term $K_1$, by $(\ref{eq1})_1$, (\ref{L3.1-wuqiong}), Lemma \ref{L3.3}, integration by parts, H\"older’s and Cauchy’s inequalities, we have
\begin{align}\label{L3.4-3}
	K_1
	&= \int \diver(\rho u) |u_t|^2 \,dx                                      \nonumber \\
	&= -\int \rho u \cdot \na |u_t|^2 \,dx                                           \nonumber \\
	&= -2\int (\rho u \cdot \nabla u_t) \cdot u_t \,dx                         \nonumber \\
	&\leq C\|u\|_{L^\infty}\|\sqrt{\rho} u_t\|_{L^2}\|\nabla u_t\|_{L^2}      \nonumber \\
	&\leq C\|u\|_{H^2}\|\sqrt{\rho} u_t\|_{L^2}\|\nabla u_t\|_{L^2}        \nonumber \\
	&\leq C \|u\|^2_{H^2}\|\sqrt{\rho} u_t\|_{L^2}^2 + \frac{1}{8} \|\nabla u_t\|_{L^2}^2.
\end{align}
For the second term $K_2$, using $(\ref{eq1})_1$, (\ref{L3.1-wuqiong}), integration by parts, Lemma \ref{GN}, Lemma \ref{L3.2}, Lemma \ref{L3.3}, H\"older’s and Cauchy’s inequalities, one deduces
\begin{align}\label{L3.4-4}
	K_2
	&=\int \diver(\rho u)\cdot( u \cdot \na)u \cdot u_t \, dx                      \nonumber \\
	&= -\int \rho u \cdot \na [(u \cdot \na)u \cdot u_t] \, dx             \nonumber \\
	&\leq \int |\rho u_t||u||\na u|^2 \,dx + \int |\rho u_t||u|^2|\na^2 u| \,dx + \int \rho |u|^2|\na u||\nabla u_t| \,dx                                                    \nonumber \\
	&\leq C(\|\sqrt{\rho} u_t\|_{L^2}\|u\|_{L^\infty}\|\na u\|^2_{L^4}+\|\sqrt{\rho} u_t\|_{L^2}\|u\|^2_{L^\infty}\|\na^2 u\|_{L^2}+\|u\|^2_{L^\infty}\|\na u\|_{L^2}\|\na u_t\|_{L^2})                                                           \nonumber \\
	&\leq C(\|\sqrt{\rho} u_t\|_{L^2}\|u\|_{L^\infty}\|\na u\|_{L^2}\|u\|_{H^2}+\|\sqrt{\rho} u_t\|_{L^2}\|u\|^2_{L^\infty}\|u\|_{H^2}+\|u\|^2_{L^\infty}\|\na u\|_{L^2}\|\na u_t\|_{L^2})                                                           \nonumber \\
	&\leq C(1+\|u\|^4_{L^\infty})\|\sqrt{\rho} u_t\|^2_{L^2}+C\|u\|_{H^2}^2+C\|u\|^4_{L^\infty}+\frac{1}{8} \|\na u_t\|_{L^2}^2                                                          \nonumber \\
	&\leq C(1+\|u\|^2_{H^2})\|\sqrt{\rho} u_t\|^2_{L^2}+C\|u\|_{H^2}^2+C+\frac{1}{8} \|\na u_t\|_{L^2}^2.
\end{align}
For $K_3$, applying Lemma \ref{GN}, H\"older’s and Cauchy’s inequalities and the following estimates
\begin{align}\label{u_t0阶}
	\begin{cases}
		\text{Poincaré's inequality:}\quad \|u_t\|_{L^2} \leq C \|\nabla u_t\|_{L^2}, \quad &\text{for Dirichlet problems,}\\
		\text{Lemma \ref{0jie} with } f = u_t: \quad \|u_t\|_{L^2} \leq C(\|\sqrt{\rho} u_t\|_{L^2} + \|\nabla u_t\|_{L^2}), \quad &\text{for Cauchy problems,}
	\end{cases}
\end{align}
we obtain
\begin{align}\label{L3.4-5}
	K_3
	&\leq C \|\sqrt{\rho} u_t\|_{L^2} \|\na u\|_{L^4} \|u_t\|_{L^4} \nonumber \\
	&\leq C \|\sqrt{\rho} u_t\|_{L^2} (\|\na u\|_{L^2}^\frac{1}{2}\|\na^2 u\|_{L^2}^\frac{1}{2}+\|\na u\|_{L^2}) (\|u_t\|_{L^2}^\frac{1}{2}\|\nabla u_t\|_{L^2}^\frac{1}{2}+\|u_t\|_{L^2})                               \nonumber \\
	&\leq C \|\sqrt{\rho} u_t\|_{L^2} \|\na u\|_{L^2}^\frac{1}{2}\|u\|_{H^2}^\frac{1}{2}(\|u_t\|_{L^2}^\frac{1}{2}\|\na u_t\|_{L^2}^\frac{1}{2}+\|u_t\|_{L^2})                               \nonumber \\
	&\leq C \|\sqrt{\rho} u_t\|_{L^2}\|u\|_{H^2}(\|\sqrt{\rho} u_t\|_{L^2}+\|\na u_t\|_{L^2}) \nonumber \\
	&\leq C (1+\|u\|^2_{H^2})\|\sqrt{\rho} u_t\|_{L^2}^2 + \frac{1}{8} \|\nabla u_t\|_{L^2}^2,
\end{align}
Now, we turn to the last term $K_4$. By integration by parts, H\"older’s and Young’s inequalities, we get
\begin{align}\label{L3.4-6}
	K_4= -\int \tau_t:\nabla u_t \,dx
     \leq C\|\tau_t\|_{L^2}\|\nabla u_t\|_{L^2}
	 \leq C\|\tau_t\|_{L^2}^2+\frac{1}{8} \|\nabla u_t\|_{L^2}^2.
\end{align}
Substituting the (\ref{L3.4-3})-(\ref{L3.4-6}) into (\ref{L3.4-2}) yields
\begin{align}\label{L3.4-7}
\frac{d}{dt} \|\sqrt{\rho} u_t\|_{L^2}^2 + \|\nabla u_t\|_{L^2}^2 \leq C(1+\|u\|^2_{H^2})\|\sqrt{\rho} u_t\|^2_{L^2}+C\|\tau_t\|_{L^2}^2 +C\|u\|^2_{H^2}+C.
\end{align}

Next, applying the t-derivative to $(\ref{eq1})_3$, one obtains
\begin{align*}
	\tau_{tt}+(u_t\cdot\nabla)\tau+(u\cdot\nabla)\tau_t-\Delta\tau_t=\partial_t \big(W(u)\tau-\tau W(u)\big) +\partial_t D(u).
\end{align*}
Multiplying this with $\tau_t$ and integrating the resulting equation over $\Omega$, one deduces by integration by parts that
\begin{align}\label{L3.4-8}
 &\frac{1}{2} \frac{d}{dt} \int|\tau_t|^2 dx + \int |\nabla \tau_t|^2 dx      \nonumber\\
 &\quad = -\int (u_t\cdot \na) \tau:\tau_t\,dx+\int \partial_t \big(W(u)\tau-\tau W(u)\big):\tau_t\,dx+\int \partial_t D(u):\tau_t\,dx                                                   \nonumber\\
 &\quad \triangleq L_1 + L_2 + L_3.
\end{align}
Terms on the right-hand side of (\ref{L3.4-8}) are estimated by (\ref{u_t0阶}), Lemma \ref{GN}, Lemma \ref{L3.3}, H\"older’s and Young's inequalities as follows
\begin{align}
  L_1 \label{L3.4-9}
  &\leq C\|u_t\|_{L^4}\|\na\tau\|_{L^4}\|\tau_t\|_{L^2}
 \nonumber\\
  &\leq C ( \|u_t\|_{L^2}^{\frac{1}{2}} \|\nabla u_t\|_{L^2}^{\frac{1}{2}} + \|u_t\|_{L^2} ) \|\tau\|_{H^2} \|\tau_t\|_{L^2}
  \nonumber\\
  &\leq C (\|\sqrt{\rho} u_t\|_{L^2} + \|\na u_t\|_{L^2})\|\tau\|_{H^2} \|\tau_t\|_{L^2}
   \nonumber\\
  &\leq C \|\sqrt{\rho} u_t\|_{L^2}^2 + C \|\tau\|_{H^2}^2 \|\tau_t\|_{L^2}^2 + \frac{1}{8} \| \nabla u_t \|_{L^2}^2,                                                               \\
  L_2 \label{L3.4-10}
  &\leq C\int |\na u_t||\tau||\tau_t|\,dx + C\int |\na u|| \tau_t|^2\,dx    \nonumber\\
  &\leq C\|\na u_t \|_{L^2} \| \tau \|_{L^\infty} \| \tau_t \|_{L^2} + C \|\na u\|_{L^2} \|\tau_t\|_{L^4}^2                                                       \nonumber\\
  &\leq C \|\na u_t\|_{L^2} \|\tau\|_{H^2} \|\tau_t\|_{L^2}
  + \| \nabla u \|_{L^2} ( \| \tau_t \|_{L^2} \| \nabla \tau_t \|_{L^2} + \| \tau_t \|_{L^2}^2)
  \nonumber\\
  &\leq C(\|\tau\|_{H^2}^2+1)\|\tau_t\|_{L^2}^2+\frac{1}{8} \|\na u_t\|_{L^2}^2+\frac{1}{2} \|\na \tau_t\|_{L^2}^2,
\end{align}
\begin{align}
  L_3 \label{L3.4-11}
  \leq C\int |\na u_t||\tau_t|\,dx
  \leq C\| \nabla u_t \|_{L^2} \| \tau_t \|_{L^2}
  \leq C \big\| \tau_t \big\|_{L^2}^2 + \frac{1}{8} \| \nabla u_t \|_{L^2}^2.
\end{align}
Plugging (\ref{L3.4-9})-(\ref{L3.4-11}) into (\ref{L3.4-8}), one gets
\begin{align}\label{L3.4-12}
  \frac{1}{2} \frac{d}{dt} \|\tau_t\|_{L^2}^2  + \|\na \tau_t\|_{L^2}^2
  \leq C \|\sqrt{\rho} u_t\|_{L^2}^2 + C(\|\tau\|_{H^2}^2+1)\|\tau_t\|_{L^2}^2 + \frac{3}{8} \| \nabla u_t \|_{L^2}^2.
\end{align}
Combining (\ref{L3.4-7}) with (\ref{L3.4-12}) yields
\begin{align*}
  &\frac{d}{dt} ( \|\sqrt{\rho} u_t \|_{L^2}^2 + \| \tau_t \|_{L^2}^2 ) + \| \na u_t \|_{L^2}^2 + \| \na \tau_t \|_{L^2}^2                                                        \nonumber \\
  &\quad \leq C \big( 1 + \| u \|_{H^2}^2 + \| \tau \|_{H^2}^2 \big) \big( \|\sqrt{\rho} u_t \|_{L^2}^2 + \| \tau_t \|_{L^2}^2 \big) + C \| u \|_{H^2}^2 + C.
\end{align*}
Multiplying the above identity with $t$ and integrating the resulting equation over $[0, \tilde{t}\,]$ with $0 \leq \tilde{t} \leq T$ yield
\begin{align*}
	&\tilde{t} \|\sqrt{\rho} u_t(\tilde{t}) \|_{L^2}^2 + \tilde{t} \| \tau_t(\tilde{t}) \|_{L^2}^2 + \int_0^{\tilde{t}} t \| \nabla u_t \|_{L^2}^2 + t \| \nabla \tau_t \|_{L^2}^2 \, dt
	\nonumber \\
	&\quad \leq  \int_0^{\tilde{t}} (\|\sqrt{\rho} u_t \|_{L^2}^2 + \| \tau_t \|_{L^2}^2) \, dt +C \int_{0}^{\tilde{t}} \big(1 + \|u\|_{H^2}^2 + \|\tau\|_{H^2}^2 \big) \big( t\|\sqrt{\rho} u_t\|_{L^2}^2 + t\|\tau_t\|_{L^2}^2 \big)\, dt + C,
\end{align*}
which together with Gronwall’s inequality and Lemma \ref{L3.2} completes the proof.
\end{proof}

\begin{Lemma}\label{L3.5}
Let $\Omega$ be either a bounded smooth domain in $\mathbb{R}^2$ or the whole space $\mathbb{R}^2$. Under the assumptions of Theorem\ref{thm1} or Theorem\ref{thm2}, it holds that for every $0<T<T^{*}$,
\begin{align}\label{L3.5-0}
   \sup_{0 \leq t \leq T} \big(t \|\nabla^2 u\|_{L^2}^2 + t \|\nabla^2 \tau)\|_{L^2}^2\big)
    +\int_{0}^{T} \|(\na u,\na \tau)\|_{L^\infty}^{1+\alpha} + \|(\nabla^2 u,\nabla^2\tau)\|_{L^q}^{1+\alpha} \,dt&
    \nonumber \\
   \quad +\int_{0}^{T}  t\|(\na u,\na\tau)\|_{L^\infty}^2 + t\|(\na^2 u,\na^2\tau)\|_{L^q}^2 \,dt
   \leq C.&
\end{align}
where $q\in(2,\infty)$ is an fixed constant and $\alpha\in(0,\frac{1}{q-1})$.
\end{Lemma}
\begin{proof}
By (\ref{L3.3-14}), Lemma \ref{L3.3} and Lemma \ref{L3.4},, we directly know that
\begin{align}\label{L3.5-1}
  \sup_{0 \leq t \leq T} \big(t \|\nabla^2 u\|_{L^2}^2 + t \|\nabla^2 \tau\|_{L^2}^2\big)
  \leq C \sup_{0 \leq t \leq T} \big(t\|\sqrt{\rho}u_t\|_{L^2}+t\|\tau_t\|_{L^2}+t\|\na u\|^4_{L^2}+t\|\na\tau\|^4_{L^2}+1\big)
  \leq C.
\end{align}
In order to estimate the remaining terms, we first prove that
\begin{align}\label{L3.5-2}
  \int_0^T \|\sqrt{\rho} u_t\|_{L^q}^{1+\alpha} +\|\tau_t\|_{L^q}^{1+\alpha} + t \|\sqrt{\rho} u_t\|_{L^q}^2 + t \|\tau_t\|_{L^q}^2 \,dt \leq C.
\end{align}
By (\ref{L3.1-wuqiong}), (\ref{u_t0阶}) and the Sobolev embedding theorem, we obtain for any $q\in(2,\infty)$ that
\begin{align}\label{L3.5-3}
	\| \sqrt{\rho} u_t \|_{L^q} \leq C \| u_t \|_{L^q} \leq C \| u_t \|_{H^1} \leq C (\| \sqrt{\rho} u_t \|_{L^2} + \| \nabla u_t \|_{L^2}).
\end{align}
In addition, by (\ref{L3.5-1}), H\"older’s and Young’s inequalities, it holds for any $p\in(q,\infty)$ and $\alpha\in(0,\frac{1}{q-1})$ that
\begin{align}\label{L3.5-4}
	&\|\sqrt{\rho} u_t\|_{L^q}^{1+\alpha} + \|\tau_t\|_{L^q}^{1+\alpha}
	\nonumber \\
	&\quad \leq C \| \sqrt{\rho} u_t \|_{L^2}^{\frac{2(p-q)(1+\alpha)}{q(p-2)}}
	\| \sqrt{\rho} u_t \|_{L^p}^{\frac{p(q-2)(1+\alpha)}{q(p-2)}}
	+ C\| \tau_t \|_{L^2}^{\frac{2(p-q)(1+\alpha)}{q(p-2)}} \|\tau_t\|_{L^p}^{\frac{p(q-2)(1+\alpha)}{q(p-2)}}
	\nonumber \\
	&\quad \leq C \| \sqrt{\rho} u_t \|_{L^2}^{\frac{2(p-q)(1+\alpha)}{q(p-2)}}
	 (\| \sqrt{\rho} u_t \|_{L^2} + \| \nabla u_t \|_{L^2})^{\frac{p(q-2)(1+\alpha)}{q(p-2)}}
	+ C\| \tau_t \|_{L^2}^{\frac{2(p-q)(1+\alpha)}{q(p-2)}} \|\tau_t\|_{H^1}^{\frac{p(q-2)(1+\alpha)}{q(p-2)}}
	\nonumber \\
	&\quad \leq C \| \sqrt{\rho} u_t \|_{L^2}^{1+\alpha}
	+C \| \sqrt{\rho} u_t \|_{L^2}^{\frac{2(p-q)(1+\alpha)}{q(p-2)}}\| \nabla u_t \|_{L^2}^{\frac{p(q-2)(1+\alpha)}{q(p-2)}}
	+C\| \tau_t \|_{L^2}^{1+\alpha}
	+C \| \tau_t \|_{L^2}^{\frac{2(p-q)(1+\alpha)}{q(p-2)}}\| \nabla \tau_t \|_{L^2}^{\frac{p(q-2)(1+\alpha)}{q(p-2)}}
	\nonumber \\
	&\quad \leq C \| \sqrt{\rho} u_t \|_{L^2}^2 + C \|\na u_t\|_{L^2}^{\frac{p(q-2)(1+\alpha)}{q(p-2)-(p-q)(1+\alpha)}}
	 + C \| \tau_t \|_{L^2}^2 + C \|\na \tau_t\|_{L^2}^{\frac{p(q-2)(1+\alpha)}{q(p-2)-(p-q)(1+\alpha)}} + C
	\nonumber \\
	&\quad \leq C \| \sqrt{\rho} u_t \|_{L^2}^2 + C \| \tau_t \|_{L^2}^2 + C t \|\na u_t\|_{L^2}^2
	 + C t \|\na \tau_t\|_{L^2}^2
	+ C t^{-\frac{p(q-2)(1+\alpha)}{q(p-2)(1-\alpha)}} + C.
\end{align}
Choosing $p = \frac{2(1-\alpha)}{1-\alpha(q-1)} q$ in the above inequality, we have
\begin{align*}
 -1<-\frac{p(q-2)(1+\alpha)}{q(p-2)(1-\alpha)}=-\frac{(q-2)(1+\alpha)}{q-1-\alpha}<0.
\end{align*}
Thanks to this and using (\ref{L3.5-4}), Lemma \ref{L3.3} and Lemma \ref{L3.4}, we obtain (\ref{L3.5-2}).

It follows from Lemma \ref{stokes}-\ref{poisson}, Lemma \ref{L3.2}-\ref{L3.3}, the Sobolev embedding theorem, H\"older’s and Young’s inequalities that
\begin{align}\label{L3.5-5}
	\|\na^2 u\|_{L^{q}}^{1+\alpha}
	&\leq C \big( \| \rho u_t \|_{L^{q}}  + \| \rho(u\cdot \na)u \|_{L^{q}} + \| \diver \tau \|_{L^{q}} + \| u \|_{L^{q}} \big)^{1+\alpha}
	\nonumber \\
	&\leq C \big( \| \sqrt{\rho} u_t \|_{L^{q}}^{1+\alpha}  + \| u\cdot \na u \|_{L^{q}}^{1+\alpha} + \| \nabla \tau \|_{L^{q}}^{1+\alpha} + \| u \|_{H^1}^{1+\alpha} \big)
	\nonumber \\
	& \leq C \big( \| \sqrt{\rho} u_t \|_{L^{q}}^{1+\alpha}  + \| u \|_{L^{r}}^{1+\alpha} \| \na u \|_{L^{s}}^{1+\alpha} + \| \nabla \tau \|_{L^{q}}^{1+\alpha} + \| u \|_{H^1}^{1+\alpha} \big)
	\nonumber \\
	& \leq C \big( \| \sqrt{\rho} u_t \|_{L^{q}}^{1+\alpha}  + \| u \|_{H^1}^{1+\alpha} \| u \|_{H^2}^{1+\alpha} + \|\tau \|_{H^2}^{1+\alpha} + \| u \|_{H^1}^{1+\alpha} \big)
	\nonumber \\
	&\leq C\| \sqrt{\rho} u_t \|_{L^{q}}^{1+\alpha}  + C\| u \|_{H^2}^{1+\alpha}+ C\|\tau \|_{H^2}^{1+\alpha} + C,
\end{align}
and
\begin{align} \label{L3.5-6}
	\| \nabla^2 \tau\|_{L^{q}}^{1+\alpha}
	&\leq C \big(\| \tau_t \|_{L^{q}} + \| (u\cdot\na) \tau \|_{L^{q}} + \|Q(\tau,\na u)\|_{L^{q}} + \|D(u)\|_{L^{q}}+\|\tau\|_{L^{q}} \big)^{1+\alpha}                       \nonumber \\
	&\leq C \big(\| \tau_t \|_{L^{q}}^{1+\alpha} + \| u \|_{L^{r}}^{1+\alpha} \| \na \tau \|_{L^{s}}^{1+\alpha} + \| \tau \|_{L^{r}}^{1+\alpha} \| \na u \|_{L^{s}}^{1+\alpha} +\|\na u\|_{L^{p}}^{1+\alpha}+ \|\tau\|_{H^1}^{1+\alpha} \big)                \nonumber \\
	&\leq C \big(\| \tau_t \|_{L^{q}}^{1+\alpha} + \| u \|_{H^1}^{1+\alpha} \| \tau \|_{H^2}^{1+\alpha} + \| \tau \|_{H^1}^{1+\alpha} \| u \|_{H^2}^{1+\alpha} +\| u\|_{H^2}^{1+\alpha}+ \|\tau\|_{H^1}^{1+\alpha} \big)                                        \nonumber \\
	&\leq C\| \tau_t \|_{L^{q}}^{1+\alpha} + C\| u\|_{H^2}^{1+\alpha} + C\| u \|_{H^2}^{1+\alpha} + C,
\end{align}
where $r,s\in (q,\infty)$.\\
Similarly, we obtain
\begin{align}\label{L3.5-7}
  t\|\na^2 u\|_{L^{q}}^{2}
  &\leq Ct\| \sqrt{\rho} u_t \|_{L^{q}}^{2}  + Ct\| u \|_{H^2}^{2}+ Ct\|\tau \|_{H^2}^{2} + Ct,
\end{align}
and
\begin{align} \label{L3.5-8}
	t\| \nabla^2 \tau\|_{L^{q}}^{2}
	&\leq Ct\| \tau_t \|_{L^{q}}^{2} + Ct\| u\|_{H^2}^{2} + Ct\| u \|_{H^2}^{2} + Ct.
\end{align}
Integrating (\ref{L3.5-5})-(\ref{L3.5-8}) over $(0, T)$, and summing the results up, one deduces by Corollary\ref{C3.1} and (\ref{L3.5-2}) that
\begin{align} \label{L3.5-9}
	\int_{0}^{T} (\|\nabla^2 u\|_{L^q}^{1+\alpha}+ \|\nabla^2 \tau\|_{L^q}^{1+\alpha}) \,dt + \int_{0}^{T} (t\|\nabla^2 u\|_{L^q}^2+t\|\nabla^2 \tau\|_{L^q}^2) \,dt \leq C.
\end{align}

Finally, using Lemma \ref{GN} and Young's inequality, one deduces by (\ref{L3.5-9}) and  Lemma \ref{L3.3} that
\begin{align}\label{L3.5-10}
  &\int_{0}^{T}\big(\| \na u \|_{L^{\infty}}^{1+\alpha}  + t\| \na u \|_{L^{\infty}}^{2}  \big) \,dt
  \nonumber \\
  &\quad \leq C\int_0^t \Big( \|\nabla^2 u\|_{L^q}^{1/2} \| \nabla u \|_{L^2}^{1/2} + \|\nabla u\|_{L^2} \Big)^{1+\alpha} + t \Big( \|\nabla^2 u\|_{L^q}^{1/2} \| \nabla u \|_{L^2}^{1/2} + \|\nabla u\|_{L^2} \Big)^2 \, dt
  \nonumber \\
  &\quad \leq C \int_{0}^{T} \big( \|\na u\|_{L^{2}}^{1+\alpha} + \|\na^2 u\|_{L^{q}}^{1+\alpha} + t \|\na u\|_{L^{2}}^2 + t \|\na^2 u\|_{L^{q}}^2 \big) \,dt
  \nonumber \\
  &\quad \leq C.	
\end{align}
Using the same method, one obtains
\begin{align}\label{L3.5-11}
  \int_{0}^{T} \big(\| \na \tau \|_{L^{\infty}}^{1+\alpha}+ t\| \na \tau \|_{L^{\infty}}^{2} \big) \,dt \leq C.
\end{align}
Combining (\ref{L3.5-1}), (\ref{L3.5-9}) and (\ref{L3.5-10})-(\ref{L3.5-11}), the conclusion follows.
\end{proof}

\begin{Lemma}\label{L3.6}
Let $\Omega$ be either a bounded smooth domain in $\mathbb{R}^2$ or the whole space $\mathbb{R}^2$. Under the assumptions of Theorem\ref{thm1} or Theorem\ref{thm2}, it holds that for every $0<T<T^{*}$ and $\tilde{q}\in(2,\infty)$,
\begin{align}\label{L3.6-0}
	\sup_{0 \leq t \leq T}  (\|\,\rho_t\|_{L^2} + \| \nabla \rho\|_{L^2\cap L^q})
	+ \int_0^T \|\,\rho_t\|_{L^q}^{\tilde{q}} \, dt \leq C,
\end{align}
where  $q$ is an fixed constant.
\end{Lemma}

\begin{proof}
For $2\leq p \leq q$ with $q\in(2,\infty)$ is a fixed constant. Applying $\na$ to $(\ref{eq1})_1$ and multiplying the resultant with $p|\na\rho|^{P-2}\na\rho$, one gets by integration by parts that
\begin{align*}
  \frac{d}{dt} \|\nabla \rho\|_{L^p}^p
  &= -\int \big( (\nabla u)^{\top} \nabla \rho + (u \cdot \nabla) \nabla \rho \big) \cdot \big(p |\nabla \rho|^{p-2} \na \rho \big) \,dx                                                    \nonumber \\
  &= -\int (\nabla u)^{\top} \nabla \rho \cdot p |\nabla \rho|^{p-2} \na \rho \,dx
  \nonumber \\
  &\leq C \int |\nabla u||\nabla \rho|^{p} \,dx                                      \nonumber \\
  &\leq C \|\nabla u\|_{L^{\infty}}\|\nabla \rho\|_{L^p}^p
\end{align*}
and, thus,
\begin{align*}
	\frac{d}{dt} \|\nabla \rho\|_{L^p} \leq  C \|\nabla u\|_{L^{\infty}}\|\nabla \rho\|_{L^p}.
\end{align*}
Applying Gronwall's inequality and Lemma \ref{L3.5}, one can get by taking $p = 2$ and $p = q$, respectively,
\begin{align}\label{L3.6-1}
	\sup_{0 \leq t \leq T} \| \nabla \rho \|_{L^2\cap L^q} \leq C .
\end{align}
By $(\ref{eq1})_1$, Lemma {\ref{GN}}, the Sobolev embedding theorem, H\"older’s and Young’s inequalities, it holds that
\begin{align*}
	\|\,\rho_t\|_{L^2}
	\leq \|u \cdot \na \rho\|_{L^2}
	\leq C \|u\|_{L^{\frac{2q}{q-2}}}\| \na\rho\|_{L^q}
	\leq C \|u\|_{H^1}\|\na\rho\|_{L^q} ,
\end{align*}
and for any $r \in (2,\infty)$,
	\begin{align*}
		\|\,\rho_t\|_{L^q}
		&\leq \|u \cdot \na \rho\|_{L^q}                             \nonumber \\
		&\leq C \|u\|_{L^\infty}\|\na\rho\|_{L^q}                    \nonumber \\
		&\leq C (\|u\|_{L^2}^{\frac{r-2}{2(r-1)}}\|\na u\|_{L^r}^{\frac{r}{2(r-1)}}+\|u\|_{L^2})
		\| \na\rho\|_{L^q}                                           \nonumber \\
		&\leq C (\|u\|_{L^2}+\|\na u\|_{L^r})\| \na\rho\|_{L^q}      \nonumber \\
		&\leq C (1+\|\na u\|_{L^2}+\|\na u\|_{L^2}^\frac{2}{r}\|\na^2 u\|_{L^2}^\frac{r-2}{r})\| \na\rho\|_{L^q}.
	\end{align*}
	It follows from the above inequalities, Lemma \ref{L3.3} and Lemma \ref{L3.5}, that
	\begin{align}\label{L3.6-2}
		&\sup_{0 \leq t \leq T} \|\,\rho_t\|_{L^2} + \int_0^T \|\,\rho_t\|_{L^q}^{\frac{2r}{r-2}} \, dt
		\nonumber \\
		&\quad \leq C\sup_{0 \leq t \leq T} \|u\|_{H^1}\|\na\rho\|_{L^q}+ C\int_0^T (1+\|\na u\|_{L^2}^{\frac{2r}{r-2}}+\|\na u\|_{L^2}^\frac{4}{r-2}\|\na^2 u\|_{L^2}^2)\| \na\rho\|_{L^q}^{\frac{2r}{r-2}} \, dt
		\nonumber \\
		&\quad \leq C + C\int_0^T (1+\|\na^2 u\|_{L^2}^2) \, dt
		\leq C.
	\end{align}
	Since $r>2$ is arbitrary, for any $\tilde{q} \in (2,\infty)$, we choose $r=\frac{2\tilde{q}}{\tilde{q}-2}$. It follows from (\ref{L3.6-2}) that
	 \begin{align}\label{L3.6-3}
	 	\sup_{0 \leq t \leq T} \|\,\rho_t\|_{L^2}+\int_0^T \|\,\rho_t\|_{L^q}^{\tilde{q}} \, dt \leq C.
	 \end{align}
Combining (\ref{L3.6-1}) with (\ref{L3.6-3}), the proof is complete.
\end{proof}

We are now ready to prove Theorems \ref{thm1}-\ref{thm2}. Define
\begin{align*}
	(\rho, u,\tau)(x, T^*) \triangleq \lim_{t \to T^*} (\rho, u, \tau)(x, t).
\end{align*}
By the a prior estimates established in Lemmas \ref{L3.1}-\ref{L3.6}, we obtain that $(\rho, u,\tau)(x, T^*)$ satisfies the initial condition required in Lemma \ref{local}. Therefore, we can take it as the initial data at the time $t = T^*$ and extend the local strong solution beyond $T^*$. This contradicts the definition of $T^*$. Hence, the proof Theorems \ref{thm1}-\ref{thm2} is complete.

\section*{Acknowledgements}

This work was supported by National Key R\&D Program of China (No. 2021YFA1002900) and Guangdong Provincial Key Laboratory of Applied Mathematics and Artificial Intelligence (No. 2026B1212020015).

\bigskip

{\bf Data Availability:} Data sharing is not applicable to this article.

\bigskip

{\bf Conflict of Interest:} The authors declare that they have no conflict of interest.

\bibliographystyle{amsplain}

\begingroup
\footnotesize

\makeatletter
\renewcommand{\@biblabel}[1]{\textbf{[#1]}}
\providecommand{\MR}[1]{}
\renewcommand{\MR}[1]{}
\providecommand{\MRhref}[2]{}
\renewcommand{\MRhref}[2]{}
\renewcommand{\emph}[1]{#1}
\renewcommand{\textit}[1]{#1}
\renewcommand{\itshape}{\upshape}
\makeatother

\providecommand{\bysame}{\leavevmode\hbox to3em{\hrulefill}\thinspace}
\providecommand{\MR}{\relax\ifhmode\unskip\space\fi MR }
\providecommand{\MRhref}[2]{%
  \href{http://www.ams.org/mathscinet-getitem?mr=#1}{#2}
}
\providecommand{\href}[2]{#2}

\endgroup
\end{document}